\documentclass[11pt]{amsart}

\usepackage{amsfonts,amsmath,amssymb,amsthm}
\allowdisplaybreaks[4]

\usepackage[colorlinks,linkcolor=red,citecolor=green]{hyperref}
\usepackage{makecell}
\usepackage{graphics}
\usepackage{xcolor}
\usepackage{tikz}

\newtheorem{theorem}{Theorem}
\newtheorem{lemma}[theorem]{Lemma}
\newtheorem{remark}[theorem]{Remark}

\numberwithin{theorem}{section}
\numberwithin{equation}{section}

\begin{document}

\setlength{\baselineskip}{1.1\baselineskip}

\title[Sharp bounds for the P\'{o}lya functional]{Sharp bounds for the P{\'o}lya functional on convex domains}

\author{Wei Zhang}
\address{School of Mathematics and Statistics\\
Lanzhou University\\
Lanzhou, 730000, Gansu Province, China.}
\email{zhangw@lzu.edu.cn}

\author{Qi Zhou}
\address{School of Mathematics and Statistics\\
Lanzhou University\\
Lanzhou, 730000, Gansu Province, China.}
\email{zhouqi2025@lzu.edu.cn, zhouqimath20@lzu.edu.cn}

\date{}

\maketitle

\begin{abstract}
	In this paper, we establish the sharp lower bound for the P\'{o}lya functional on bounded convex domains in $\mathbb{R}^n$, thereby completing the proof of a conjecture of van den Berg, Buttazzo and Pratelli. We also present a direct proof of the sharp upper bound. A key step in both proofs is to choose suitable auxiliary functions to obtain integral identities involving the mean curvature of the level sets of the torsion function.
\end{abstract}



\section{Introduction}

Let $\Omega\subset\mathbb{R}^n$ be a bounded domain. Assume that $u\in C^\infty(\Omega)\cap C(\bar\Omega)$ is the unique solution of the Dirichlet problem 
\begin{align*}
\begin{cases}
-\Delta u=1 \quad \mathrm{in} \ \Omega, \\[0.2cm]
\hspace{0.65cm}u=0 \quad \mathrm{on}\ \partial\Omega.
\end{cases}
\end{align*}
The torsional rigidity of $\Omega$ is given by \[T(\Omega)=\int_\Omega udx. \] Let $\lambda_1(\Omega)$ be the first Dirichlet eigenvalue of $-\Delta$ in $\Omega$. It is well known that \[\lambda_1(\Omega)=\inf_{0\neq v\in H_0^1(\Omega)}\frac{\int_\Omega|\nabla v|^2dx}{\int_\Omega v^2dx}. \] We consider the scaling invariant eigenvalue-torsion product \[\frac{\lambda_1(\Omega)T(\Omega)}{|\Omega|}, \] which will be referred to as the P\'{o}lya functional. This functional was first studied by P\'{o}lya \cite{Polya1947}, P\'{o}lya and Szeg\H{o} \cite{Polya-Szego-book1951}. The classical P\'{o}lya inequality states that \[\frac{\lambda_1(\Omega)T(\Omega)}{|\Omega|}\leq 1. \] In 2016, van den Berg, Ferone, Nitsch and Trombetti \cite{vandenBerg-etal-IEOT2016} proved that the above inequality is strict and that the constant $1$ is sharp among all bounded domains. Since then, the problem of obtaining sharp lower or upper bounds on this functional and its extremals for certain classes of domains has been extensively investigated, and especially in the last decade. In the following, we restrict ourselves to the class of bounded convex domains. 

In \cite{vandenBerg-etal-IEOT2016}, van den Berg, Ferone, Nitsch and Trombetti also obtained lower and upper bounds for the P\'{o}lya functional for bounded convex domains in $\mathbb{R}^n$. Later, the same authors proved the sharp lower bound $\pi^2/24$ for planar isosceles triangles and rhombi in \cite{vandenBerg-etal-RMI2020}. Based on these partial results, in 2021, van den Berg, Buttazzo and Pratelli \cite[Conjecture 4.2]{vandenBerg-etal-CCM2021} conjectured that, among all bounded convex domains in $\mathbb{R}^n$ with $n\geq 2$, the P\'{o}lya functional approaches its lower and upper bounds by appropriate thin domain sequences. More precisely, for any bounded convex domain $\Omega\subset\mathbb{R}^n$ with $n\geq2$, it is conjectured that 
\[\frac{\pi^2}{2(n+1)(n+2)}<\frac{\lambda_1(\Omega)T(\Omega)}{|\Omega|}<\frac{\pi^2}{12}, \] and these bounds are sharp. 

For bounded convex domains in $\mathbb{R}^n$, Brasco and Mazzoleni \cite{Brasco-Mazzoleni2020} improved the lower bound in \cite{vandenBerg-etal-IEOT2016} and proved that \[\frac{\lambda_1(\Omega)T(\Omega)}{|\Omega|}\geq\frac{\pi^2}{4n(n+2)}. \] This lower bound was extended to the $p$-Laplacian by Briani, Buttazzo and Prinari \cite{Briani-etal-CVPDE2022}. For planar convex domains, Ftouhi \cite{Ftouhi-2022} refined the upper bound in \cite{vandenBerg-etal-IEOT2016}. In 2024, Ba\~{n}uelos and Mariano \cite{Banuelos-Mariano-arXiv2024} proved the conjectured inequalities for planar triangles and rectangles. Recently, Deng \cite{Deng-arXiv2026} proved the conjecture in dimension two in full extent. For arbitrary dimensions, by extending Deng's method, Colbrook \cite{Colbrook2026} obtained the sharp upper bound in the conjecture.

In this paper, we resolve the conjecture by establishing the sharp lower bound for $n\geq3$ by an argument that also applies in dimension two. We also give a direct proof of the upper bound.
\begin{theorem}\label{Theorem1.1}
Let $\Omega\subset\mathbb{R}^n$ be a bounded convex domain with $n\geq2$. Then we have 
\begin{align}\label{Conjecture-2021}
\frac{\pi^2}{2(n+1)(n+2)}<\frac{\lambda_1(\Omega)T(\Omega)}{|\Omega|}<\frac{\pi^2}{12}.
\end{align} 
Moreover, both constants in inequality \eqref{Conjecture-2021} are sharp.
\end{theorem}

Let $M=\max_{\bar\Omega}u$. As a byproduct of our approach, we also obtain the following sharp estimates
\begin{align}\label{byproduct}
\frac{4}{(n+1)(n+2)}<\frac{T(\Omega)}{M|\Omega|}<\frac{2}{3},
\end{align}
which are of independent interest. In 2018, Henrot, Lucardesi and Philippin \cite{Henrot-etal-ESAIM2018} proved that \[\frac{1}{(n+1)^2}\leq\frac{T(\Omega)}{M|\Omega|}\leq\frac{2}{3}. \] They also showed that the upper bound is sharp. Later, Della Pietra, Gavitone, and Guarino Lo Bianco \cite{DellaPietra-etal-JDE2018} improved the lower bound to $2/(n(n+2))$. In dimension two, the sharp lower bound $1/3$ was conjectured by Henrot, Lucardesi and Philippin \cite{Henrot-etal-ESAIM2018} and proved by Deng \cite{Deng-arXiv2026}.

We conclude the introduction by briefly describing the strategy of the proof. For the lower bound, we first establish a sharp estimate for the torsional rigidity by choosing a suitable auxiliary function and integrating by parts over the superlevel sets of the torsion function. We then combine this estimate with Payne's inequality to obtain the desired result. For the upper bound, a similar argument yields a differential inequality, which enables us to estimate the Rayleigh quotient of a suitable function.

\begin{remark}
	By extending the method developed in this paper to the $p$-Laplacian, we have also obtained an affirmative answer to Problem 3 in \cite{Briani-etal-CVPDE2022} for all $1<p<\infty$.
\end{remark}

\section{Proof of Theorem \ref{Theorem1.1}}

We now turn to the proof of Theorem 1.1, starting with the lower bound.

\subsection{The lower bound}\label{section2.1}

The strict $1/2$-concavity of the torsion function on bounded convex domains is standard in the convexity theory of elliptic PDEs. It plays a crucial role in our proof of the lower bound. The concavity of $\sqrt{u}$ was established by Makar-Limanov \cite{Makar-Limanov1971} in dimension two and by Kennington \cite{Kennington1985} in arbitrary dimensions. Using the constant rank theorem, Korevaar and Lewis \cite{Korevaar-Lewis1987} obtained the following strict concavity result, see also \cite{Caffarelli-Friedman1985,Kawohl1986}.
\begin{lemma}\label{Lemma2.1}
Let $\Omega\subset\mathbb{R}^n$ be a bounded convex domain and $u$ be its torsion function. Then \[D^2\sqrt{u}<0 \quad \mathrm{in} \ \Omega.\]
\end{lemma}

By Lemma \ref{Lemma2.1}, $u$ has a unique maximum point in $\Omega$. We may assume $u(0)=M=\max_{\bar\Omega}u$. For each $t\in(0, M)$, we define \[\Omega_t=\{x\in\Omega: u(x)>t\}. \] Again by Lemma \ref{Lemma2.1}, $\Omega_t\subset\subset\Omega$ is a convex domain and $\partial\Omega_t$ is a smooth convex hypersurface. Moreover, $u-t$ is the torsional function of $\Omega_t$. Hence, $\sqrt{u-t}$ is strictly concave in $\Omega_t$ and 
\begin{align}\label{def-T-Omegat}
T(\Omega_t)=\int_{\Omega_t}|\nabla u|^2dx=\int_{\Omega_t}(u-t)dx. 
\end{align} 
Applying the gradient estimate \cite[Theorem 3.2]{DellaPietra-etal-JDE2018} to the torsion function $u-t$ in $\Omega_t$, we obtain
\begin{align}\label{Gradient-estimate}
|\nabla u|^2\leq 2(M-u) \quad \mathrm{in}\ \Omega_t.
\end{align}
This is equivalent to $|\nabla\sqrt{2(M-u)}|\leq1$ in $\Omega_t$. For each $x\in\Omega_t$, integrating along the segment from $0$ to $x$ gives
\begin{align*}
\sqrt{2(M-u(x))}=&\int_0^1\frac{d}{ds}\sqrt{2(M-u(sx))}ds\\
=&\int_0^1\nabla\sqrt{2(M-u(sx))}\cdot xds\leq|x|.
\end{align*}
It follows that 
\begin{align}\label{quadratic-growth}
u(x)\geq M-\frac12|x|^2 \quad \mathrm{for} \ x\in\Omega_t.
\end{align}
In particular, $B_{\sqrt{2(M-t)}}(0)\subset\Omega_t$. Now for any $x\in\Omega_t$ and $y\in B_{\sqrt{2(M-t)}}(0)\subset\Omega_t$, by the concavity of $\sqrt{u-t}$ in $\Omega_t$, we obtain 
\begin{align}\label{slope-compare}
\sqrt{u(y)-t}\leq\sqrt{u(x)-t}+\frac{\nabla u(x)\cdot(y-x)}{2\sqrt{u(x)-t}}.
\end{align}
Multiplying $2\sqrt{u(x)-t}$ on both sides of \eqref{slope-compare} and applying \eqref{quadratic-growth}, we have
\begin{align}\label{equ-to-f}
\begin{split}
2(u(x)-t)-x\cdot\nabla u(x)\geq&~2\sqrt{u(x)-t}\sqrt{u(y)-t}-y\cdot\nabla u(x)\\
\geq&\sqrt{2(u(x)-t)}\sqrt{2(M-t)-|y|^2}-y\cdot\nabla u(x).
\end{split}
\end{align}
Set \[f(y)=\sqrt{2(u(x)-t)}\sqrt{2(M-t)-|y|^2}-y\cdot\nabla u(x)\] for $y\in B_{\sqrt{2(M-t)}}(0)$. To maximize $f(y)$, we take \[y_\ast=-\frac{\sqrt{2(M-t)}}{\sqrt{|\nabla u(x)|^2+2(u(x)-t)}}\nabla u(x), \] and obtain 
\begin{align}\label{max-f}
\max_{y\in B_{\sqrt{2(M-t)}}(0)}f(y)=f(y_\ast)=\sqrt{2(M-t)}\sqrt{|\nabla u(x)|^2+2(u(x)-t)}.
\end{align} 
Combining \eqref{equ-to-f} and \eqref{max-f}, we have 
\begin{align}\label{equ-after-max}
2(u(x)-t)-x\cdot\nabla u(x)\geq\sqrt{2(M-t)}\sqrt{|\nabla u(x)|^2+2(u(x)-t)}, \quad \mathrm{for} \ x\in\Omega_t. 
\end{align} 
Thus
\begin{align}\label{Int-after-max}
2\int_{\Omega_t}(u-t)dx-\int_{\Omega_t}x\cdot\nabla udx\geq\sqrt{2(M-t)}\int_{\Omega_t}\sqrt{|\nabla u|^2+2(u-t)}dx.
\end{align}
Since $u=t$ on $\partial\Omega_t$, a simple integration by parts gives
\begin{align}\label{Int-xnablau}
-\int_{\Omega_t}x\cdot\nabla udx=n\int_{\Omega_t}(u-t)dx.
\end{align}
Inserting \eqref{Int-xnablau} into \eqref{Int-after-max}, and using the definition of $T(\Omega_t)$ in \eqref{def-T-Omegat}, we obtain
\begin{align}\label{main-estimate-1}
(n+2)T(\Omega_t)\geq\sqrt{2(M-t)}\int_{\Omega_t}\sqrt{|\nabla u|^2+2(u-t)}dx.
\end{align}

To estimate the integral on the right hand side of \eqref{main-estimate-1}, we introduce \[g=\sqrt{|\nabla u|^2+2(u-t)}. \] Since $|\nabla u|>0$ on $\partial\Omega_t$, we know $g>0$ on $\bar\Omega_t$. Recall inequality \eqref{equ-after-max}. This suggests us to introduce an auxiliary function \[h=\frac{1}{g}(2(u-t)-x\cdot \nabla u). \] By \eqref{Gradient-estimate} and \eqref{equ-after-max}, we get 
\begin{align}\label{compare-h-g}
h\geq\sqrt{2(M-t)}\geq g>0 \quad \mathrm{on} \ \bar\Omega_t. 
\end{align} 
Let $\nu$ be the outer unit normal of $\partial\Omega_t$. Multiplying both sides of equation $-\Delta u=1$ by $h$ and integrating by parts, we obtain
\begin{align*}
\int_{\Omega_t}hdx=&-\sum_{i=1}^n\int_{\Omega_t}hu_{ii}dx\\
=&-\sum_{i=1}^n\int_{\partial\Omega_t}hu_i\nu_idS+\sum_{i=1}^n\int_{\Omega_t}h_iu_idx\\
=&-\sum_{i=1}^n\int_{\partial\Omega_t}hu_i\nu_idS-\sum_{i=1}^n\int_{\Omega_t}\frac{1}{g}hg_iu_idx+\int_{\Omega_t}\frac{1}{g}|\nabla u|^2dx\underbrace{-\sum_{i, j=1}^n\int_{\Omega_t}\frac{1}{g}x_ju_{ji}u_idx}_{{\text{\textcircled{1}}}}.
\end{align*}
To eliminate the integral $\text{\textcircled{1}}$ in the last formula, we differentiate the function $g$ with respect to each variable $x_j$ $(j=1, 2, \ldots, n)$. It gives \[g_j=\frac{1}{2g}\left(2u_j+2\sum_{i=1}^nu_iu_{ij}\right), \] namely, \[\sum_{i=1}^nu_iu_{ij}=gg_j-u_j. \] Consequently, \[\text{\textcircled{1}}=-\sum_{i, j=1}^n\int_{\Omega_t}\frac{1}{g}x_ju_{ji}u_idx=\underbrace{-\sum_{j=1}^n\int_{\Omega_t}x_jg_jdx}_{\text{\textcircled{2}}}+\sum_{j=1}^n\int_{\Omega_t}\frac{1}{g}x_ju_jdx. \] Another integration by parts for $\text{\textcircled{2}}$ yields that \[\text{\textcircled{2}}=-\sum_{j=1}^n\int_{\Omega_t}x_jg_jdx=-\sum_{j=1}^n\int_{\partial\Omega_t}x_jg\nu_jdS+n\int_{\Omega_t}gdx. \] Substituting back, we obtain \[\text{\textcircled{1}}=-\sum_{j=1}^n\int_{\partial\Omega_t}x_jg\nu_jdS+n\int_{\Omega_t}gdx+\sum_{j=1}^n\int_{\Omega_t}\frac{1}{g}x_ju_jdx\] and
\begin{align*}
\int_{\Omega_t}hdx=&\underbrace{-\sum_{i=1}^n\int_{\partial\Omega_t}hu_i\nu_idS}_{\text{\textcircled{3}}}-\sum_{i=1}^n\int_{\Omega_t}\frac{1}{g}hg_iu_idx\underbrace{+\int_{\Omega_t}\frac{1}{g}|\nabla u|^2dx}_{\text{\textcircled{5}}}\\
&\underbrace{-\sum_{j=1}^n\int_{\partial\Omega_t}x_jg\nu_jdS}_{\text{\textcircled{4}}}+n\int_{\Omega_t}gdx\underbrace{+\sum_{j=1}^n\int_{\Omega_t}\frac{1}{g}x_ju_jdx}_{\text{\textcircled{6}}}.
\end{align*}
Note that, on $\partial\Omega_t$, we have \[g=|\nabla u|, \quad h=-\frac{1}{|\nabla u|}\sum_{i=1}^nx_iu_i, \quad \nu=-\frac{\nabla u}{|\nabla u|}. \] Thus 
\begin{align*}
\text{\textcircled{3}}+\text{\textcircled{4}}=&-\sum_{i=1}^n\int_{\partial\Omega_t}hu_i\nu_idS-\sum_{j=1}^n\int_{\partial\Omega_t}x_jg\nu_jdS\\
=&~0.
\end{align*}
Using the definition of $g$, we know that $|\nabla u|^2=g^2-2(u-t)$. It follows that 
\begin{align*}
\frac{1}{g}|\nabla u|^2+\frac{1}{g}\sum_{j=1}^nx_ju_j=&~g-\frac{1}{g}\left(2(u-t)-\sum_{j=1}^nx_ju_j\right)\\
=&~g-h.
\end{align*}
Equivalently, 
\begin{align*}
\text{\textcircled{5}}+\text{\textcircled{6}}=&\int_{\Omega_t}\frac{1}{g}|\nabla u|^2dx+\sum_{j=1}^n\int_{\Omega_t}\frac{1}{g}x_ju_jdx\\
=&\int_{\Omega_t}gdx-\int_{\Omega_t}hdx.
\end{align*}
Collecting the above relations, we have \[\int_{\Omega_t}hdx=-\sum_{i=1}^n\int_{\Omega_t}\frac{1}{g}hg_iu_idx+\int_{\Omega_t}gdx-\int_{\Omega_t}hdx+n\int_{\Omega_t}gdx. \] Namely, 
\begin{align}\label{main-estimate-2}
(n+1)\int_{\Omega_t}gdx=2\int_{\Omega_t}hdx+\sum_{i=1}^n\int_{\Omega_t}\frac{1}{g}hg_iu_idx.
\end{align}
Multiplying $n+1$ on both sides of \eqref{main-estimate-1}, then inserting \eqref{main-estimate-2} into it, we obtain
\begin{align*}
(n+1)(n+2)T(\Omega_t)\geq&\sqrt{2(M-t)}\cdot (n+1)\int_{\Omega_t}gdx\\
=&~2\sqrt{2(M-t)}\int_{\Omega_t}hdx\underbrace{+\sqrt{2(M-t)}\sum_{i=1}^n\int_{\Omega_t}\frac{1}{g}hg_iu_idx}_{\text{\textcircled{7}}}.
\end{align*}

Let us determine the sign of $\text{\textcircled{7}}$. For similar calculations, we refer to Ma, Ou and Zhang \cite{Ma-etal-CPAM2010} and Wang and Zhang \cite{Wang-Zhang2012}. Since $u$ satisfies $-\Delta u=1$, a direct calculation yields, for $x\neq 0$, \begin{align*}
\sum_{i=1}^ng_iu_i=&~\frac{1}{g}\left(|\nabla u|^2+\sum_{i,j=1}^nu_ju_{ji}u_i\right)\\
=&~\frac{1}{g}\left(-|\nabla u|^2\Delta u+\sum_{i,j=1}^nu_ju_{ji}u_i\right)\\
=&~\frac{1}{g}|\nabla u|^3H_{\{u=u(x)\}},
\end{align*}
where $H_{\{u=u(x)\}}$ denotes the mean curvature of the level set $\{u=u(x)\}$ at $x$. Note that this quantity vanishes at the origin, which is the unique critical point of $u$. By \eqref{compare-h-g}, the integral $\text{\textcircled{7}}$ can be estimated as follows
\begin{align*}
\text{\textcircled{7}}=&~\sqrt{2(M-t)}\sum_{i=1}^n\int_{\Omega_t}\frac{1}{g}hg_iu_idx\\
=&~\sqrt{2(M-t)}\int_{\Omega_t}\frac{1}{g^2}h|\nabla u|^3H_{\{u=u(x)\}}dx\\
\geq&~\int_{\Omega_t}|\nabla u|^3H_{\{u=u(x)\}}dx>0.
\end{align*}
Here we used the strict convexity of the level sets of the torsion function $u$ which is a corollary of Lemma \ref{Lemma2.1}. So we have
\begin{align*}
(n+1)(n+2)T(\Omega_t)\geq&~2\sqrt{2(M-t)}\int_{\Omega_t}hdx+\text{\textcircled{7}}\\
\geq&~4(M-t)|\Omega_t|+\int_{\Omega_t}|\nabla u|^3H_{\{u=u(x)\}}dx.
\end{align*}
Letting $t\rightarrow0$, we obtain
\begin{align}\label{main-estimate-lower bound}
(n+1)(n+2)T(\Omega)>4M|\Omega|.
\end{align}

To close the proof of  the lower bound, we state Payne's inequality.
\begin{lemma}[Payne \cite{Payne-ProcRoy1981}]\label{Lemma-Payne's inequality}
Let $\Omega\subset\mathbb{R}^n$ be a bounded convex domain and let $u$ be its torsion function. Then \[\lambda_1(\Omega)M\geq\frac{\pi^2}{8}. \]
\end{lemma}
\begin{proof}
For smooth convex domains, the inequality is due to Payne \cite[(3.12)]{Payne-ProcRoy1981}. Applying it to the smooth convex domain $\Omega_t$, we obtain \[\lambda_1(\Omega_t)(M-t)\geq\frac{\pi^2}{8}. \] Letting $t\rightarrow0$ and using the monotone convergence of the first Dirichlet eigenvalue, we obtain the desired inequality.
\end{proof}

Combining \eqref{main-estimate-lower bound} with Lemma \ref{Lemma-Payne's inequality}, we conclude that \[\frac{\lambda_1(\Omega)T(\Omega)}{|\Omega|}>\frac{4\lambda_1(\Omega)M}{(n+1)(n+2)}\geq\frac{\pi^2}{2(n+1)(n+2)}.\]
This completes the proof of the lower bound.

\subsection{An alternative proof of the upper bound} Our strategy for proving the upper bound is to construct a suitable test function for the Rayleigh quotient in terms of the normalized volume of $\Omega_t$. As in the proofs of Deng \cite{Deng-arXiv2026} and Colbrook \cite{Colbrook2026}, the key ingredient is a differential inequality related to $T(\Omega_t)$ and $|\Omega_t|$. We derive this inequality directly from an integral identity involving the mean curvature as in the proof of the lower bound. Moreover, our choice of the test function allows us to estimate the Rayleigh quotient directly, without introducing the second moment of the torsion function.

We begin with an estimate for $T(\Omega_t)$. Multiplying both sides of the equation $-\Delta u=1$ by the function \[P=|\nabla u|^2+2(u-t)\] and integrating by parts, we obtain
\begin{align}\label{main-estimate-3}
\begin{split}
3T(\Omega_t)&\overset{\eqref{def-T-Omegat}}{=}\int_{\Omega_t}Pdx=-\int_{\Omega_t}P\Delta udx\\
&=\int_{\partial\Omega_t}|\nabla u|^3dS+\int_{\Omega_t}\nabla P\cdot\nabla udx\\
&=\int_{\partial\Omega_t}|\nabla u|^3dS+2\int_{\Omega_t}|\nabla u|^3H_{\{u=u(x)\}}dx>\int_{\partial\Omega_t}|\nabla u|^3dS.
\end{split}
\end{align}
Note that here we used the similar argument when dealt with the integral $\text{\textcircled{7}}$ in Section \ref{section2.1}. Hence, $|\nabla u|^2+2u$ is nonconstant. By \eqref{Gradient-estimate}, we have \[3T(\Omega)=\int_{\Omega}(|\nabla u|^2+2u)dx<2M|\Omega|. \] This proves the upper bound in \eqref{byproduct}.

We now turn to the proof of the upper bound in \eqref{Conjecture-2021}. To this end, we first derive a differential inequality for the normalized volume function of $\Omega_t$. Set 
\begin{align*}
V(t)=\begin{cases}
1 & \mathrm{if} \ t=0,\\
|\Omega_t|/|\Omega| & \mathrm{if} \ 0<t<M, \\
0 & \mathrm{if} \ t=M.
\end{cases}
\end{align*} 
Since $u$ has a unique maximum point, the function $V(t)$ decreases from $1$ to $0$. On the one hand, integrating $-\Delta u=1$ over $\Omega_t$, we obtain
\begin{align}\label{volume-Omegat-1}
|\Omega_t|=\int_{\Omega_t}1dx=-\int_{\Omega_t}\Delta udx=\int_{\partial\Omega_t}|\nabla u|dS.
\end{align}
On the other hand, by the coarea formula, we have
\begin{align}\label{volume-Omegat-2}
|\Omega_t|=\int_{\Omega_t}1dx=\int_{\Omega_t}\frac{1}{|\nabla u|}|\nabla u|dx=\int_t^M\left(\int_{\partial\Omega_s}\frac{1}{|\nabla u|}dS\right)ds.
\end{align}
Differentiating with respect to $t$, we obtain
\begin{align}\label{volume-Omegat-3}
|\Omega|V'(t)=-\int_{\partial\Omega_t}\frac{1}{|\nabla u|}dS.
\end{align}
Combining \eqref{volume-Omegat-1} and \eqref{volume-Omegat-3} with the Cauchy-Schwarz inequality and \eqref{main-estimate-3}, we arrive at
\begin{align*}
|\Omega_t|^2=\left(\int_{\partial\Omega_t}|\nabla u|dS\right)^2\leq\int_{\partial\Omega_t}|\nabla u|^3dS\int_{\partial\Omega_t}\frac{1}{|\nabla u|}dS<-3T(\Omega_t)|\Omega|V'(t).
\end{align*}
This is equivalent to 
\begin{align}\label{monotonicity-1}
\frac{|\Omega_t|}{T(\Omega_t)}<-3\frac{V'(t)}{V(t)}. 
\end{align} 
By layer cake representation, we have \[T(\Omega_t)=\int_{\Omega_t}(u-t)dx =\int_t^M|\Omega_s|ds, \] namely, 
\begin{align}\label{monotonicity-2}
\frac{d}{dt}T(\Omega_t)=-|\Omega_t|. 
\end{align}
Inserting \eqref{monotonicity-2} into \eqref{monotonicity-1} yields \[\frac{d}{dt}\left(\frac{T(\Omega_t)}{V(t)^3}\right)>0. \] Thus we get 
\begin{align}\label{main-estimate-4}
T(\Omega_t)>T(\Omega)V(t)^3 \quad \mathrm{for} \ 0<t<M.
\end{align}

With the above comparison estimate in hand, we now construct a suitable test function for the Rayleigh quotient. Let $\phi$ be defined by \[\phi(t)=\int_0^t\frac{\sin(\pi V(s)/2)}{V(s)}ds \quad \mathrm{for} \ 0<t<M. \] This choice is motivated by the one-dimensional case $\Omega=(-a, a)$ $(a>0)$, in which \[V(t)=\sqrt{1-\frac{t}{M}}, \quad T(\Omega_t)=T(\Omega)V(t)^3. \] It is clear that $\cos(\pi V(u)/2)$ is a first eigenfunction. Moreover, differentiating $\cos(\pi V(t)/2)$ with respect to $t$ yields $\phi'(t)$ up to a positive constant. Both Deng \cite{Deng-arXiv2026} and Colbrook \cite{Colbrook2026} employed a similar test function with $V(t)$ replaced by $(T(\Omega_t)/T(\Omega))^{1/3}$. Our choice is based on the normalized volume of $\Omega_t$ and allows for a more direct estimate of the Rayleigh quotient.

Note that $\phi(t)$ can be extended as a $C^1$ function to $[0, M]$ with $\phi(0)=0$ and $\phi'(t)$ strictly increases from $1$ to $\pi/2$. Thus, we have $\phi(u)\in H_0^1(\Omega)$. To bound the Rayleigh quotient from above, we estimate the Dirichlet energy of $\phi(u)$ in two complementary ways. First, by the coarea formula, \eqref{volume-Omegat-1} and \eqref{monotonicity-2}, we have
\begin{align*}
\int_{\Omega}|\nabla\phi(u)|^2dx=&\int_0^M\left(\int_{\partial\Omega_t}|\nabla u|dS\right)\phi'(t)^2dt\\
=&\int_0^M|\Omega_t|\cdot\phi'(t)^2dt\\
=&-\int_0^M\frac{d}{dt}T(\Omega_t)\cdot\phi'(t)^2dt.
\end{align*}
Integrating by parts and applying \eqref{main-estimate-4}, we have
\begin{align*}
\int_{\Omega}|\nabla\phi(u)|^2dx=&~T(\Omega)+\int_0^MT(\Omega_t)\cdot(\phi'(t)^2)'dt\\
>&~T(\Omega)+T(\Omega)\int_0^MV(t)^3\cdot(\phi'(t)^2)'dt\\
=&-3T(\Omega)\int_0^MV(t)^2V'(t)\cdot\phi'(t)^2dt.
\end{align*}
By the definition of $\phi(t)$, we simply get
\begin{align}\label{main-estimate-5}
\begin{split}
\int_{\Omega}|\nabla\phi(u)|^2dx>&-3T(\Omega)\int_0^MV'(t)\cdot\sin^2\left(\frac{\pi V(t)}{2}\right)dt\\
=&~\frac32T(\Omega).
\end{split}
\end{align}

On the other hand, we have
\begin{align*}
\int_{\Omega}|\nabla\phi(u)|^2dx=&\int_0^M\left(\int_{\partial\Omega_t}|\nabla u|dS\right)\phi'(t)^2dt\\
=&\int_0^M|\Omega_t|\cdot\phi'(t)^2dt=|\Omega|\int_0^MV(t)\phi'(t)\cdot\phi'(t)dt\\
=&~|\Omega|\int_0^M\sin\left(\frac{\pi V(t)}{2}\right)\cdot\phi'(t)dt. 
\end{align*}
Then
\begin{align*}
\int_{\Omega}|\nabla\phi(u)|^2dx=&-\frac{\pi}{2}|\Omega|\int_0^M\phi(t)\cdot\cos\left(\frac{\pi V(t)}{2}\right)V'(t)dt\\
=&~\frac{\pi}{2}\int_0^M\left(\int_{\partial\Omega_t}\frac{1}{|\nabla u|}dS\right)\cdot\phi(t)\cos\left(\frac{\pi V(t)}{2}\right)dt\\
=&~\frac{\pi}{2}\int_{\Omega}\phi(u)\cos\left(\frac{\pi V(u)}{2}\right)dx, 
\end{align*}
where the last two equalities follow from \eqref{volume-Omegat-3} and the coarea formula. In a very similar way, we compute as
\begin{align*}
\int_{\Omega}\cos^2\left(\frac{\pi V(u)}{2}\right)dx=&\int_0^M\left(\int_{\partial\Omega_t}\frac{1}{|\nabla u|}dS\right)\cdot\cos^2\left(\frac{\pi V(t)}{2}\right)dt\\
=&-|\Omega|\int_0^M\cos^2\left(\frac{\pi V(t)}{2}\right)\cdot V'(t)dt\\
=&~\frac{|\Omega|}{2}.
\end{align*}
Consequently, the Cauchy–Schwarz inequality yields
\begin{align}\label{main-estimate-6}
\int_{\Omega}|\nabla\phi(u)|^2dx\leq \frac{\pi}{2}\left(\frac{|\Omega|}{2}\int_{\Omega}\phi(u)^2dx\right)^{1/2}.
\end{align}

Combining the estimates \eqref{main-estimate-5} and \eqref{main-estimate-6}, we derive \[\lambda_1(\Omega)\leq\frac{\int_{\Omega}|\nabla\phi(u)|^2dx}{\int_{\Omega}\phi(u)^2dx}\leq\frac{\pi^2|\Omega|}{8\int_{\Omega}|\nabla\phi(u)|^2dx}<\frac{\pi^2|\Omega|}{12T(\Omega)}. \] We complete the proof of the upper bound.

\section*{Declaration of AI use}

	This paper was written by the authors and was not generated by AI. OpenAI's ChatGPT was used to assist in developing and checking the proofs. The observation that the mean curvature of the level sets of the torsion function can be used to establish both bounds was made by the authors. The authors take full responsibility for the content of this paper.

\bibliographystyle{plain}

\bibliography{bib_Polya_1217}

\end{document}